\documentclass{article}
\usepackage{graphicx} 

\usepackage{graphicx}
\usepackage[dvipsnames]{xcolor}
\usepackage{tikz}
\usepackage{enumitem}
\usepackage{amsmath,amsthm,amssymb}
\usepackage{aliascnt}
\usepackage[margin=1in]{geometry}
\usepackage[colorlinks]{hyperref}
\usepackage[nameinlink,noabbrev]{cleveref}
\usepackage{yhmath}
\newtheorem{theorem}{Theorem}
\newaliascnt{proposition}{theorem}
\newtheorem{proposition}[proposition]{Proposition}
\aliascntresetthe{proposition}
\newaliascnt{lemma}{theorem}
\newtheorem{lemma}[lemma]{Lemma}
\aliascntresetthe{lemma}
\newaliascnt{corollary}{theorem}
\newtheorem{corollary}[corollary]{Corollary}
\aliascntresetthe{corollary}
\newaliascnt{exercise}{theorem}

\aliascntresetthe{exercise}
\newaliascnt{claim}{theorem}
\newtheorem{claim}[claim]{Claim}
\aliascntresetthe{claim}
\newaliascnt{conjecture}{theorem}

\aliascntresetthe{conjecture}
\newaliascnt{problem}{theorem}

\aliascntresetthe{problem}

\theoremstyle{remark}
\newaliascnt{example}{theorem}

\aliascntresetthe{example}
\newaliascnt{remark}{theorem}
\newtheorem{remark}[remark]{Remark}
\aliascntresetthe{remark}

\theoremstyle{definition}
\newaliascnt{definition}{theorem}

\aliascntresetthe{definition}

\theoremstyle{observation}
\newaliascnt{observation}{theorem}
\newtheorem{observation}[observation]{Observation}
\aliascntresetthe{observation}

\theoremstyle{question}
\newaliascnt{question}{theorem}
\newtheorem{question}[question]{Question}
\aliascntresetthe{question}

\crefname{equation}{Equation}{Equations}
\Crefname{equation}{Equation}{Equations}
\crefname{section}{Section}{Sections}
\Crefname{section}{Section}{Sections}
\crefname{theorem}{Theorem}{Theorems}
\Crefname{theorem}{Theorem}{Theorems}
\crefname{proposition}{Proposition}{Propositions}
\Crefname{proposition}{Proposition}{Propositions}
\crefname{lemma}{Lemma}{Lemmas}
\Crefname{lemma}{Lemma}{Lemmas}
\crefname{corollary}{Corollary}{Corollaries}
\Crefname{corollary}{Corollary}{Corollaries}
\crefname{definition}{Definition}{Definitions}
\Crefname{definition}{Definition}{Definitions}
\crefname{exercise}{Exercise}{Exercises}
\Crefname{exercise}{Exercise}{Exercises}
\crefname{claim}{Claim}{Claims}
\Crefname{claim}{Claim}{Claims}
\crefname{conjecture}{Conjecture}{Conjectures}
\Crefname{conjecture}{Conjecture}{Conjectures}
\crefname{problem}{Problem}{Problems}
\Crefname{problem}{Problem}{Problems}
\crefname{example}{Example}{Examples}
\Crefname{example}{Example}{Examples}
\crefname{remark}{Remark}{Remarks}
\Crefname{remark}{Remark}{Remarks}

\title{Ramsey Non-equivalence of Trees}
\author{Yamaan Attwa}

\begin{document}

\maketitle
\begin{abstract}
    We prove that no two non-isomorphic trees are Ramsey equivalent.
\end{abstract}
\section{Introduction}
Ramsey Theory is a central area in combinatorics with the general philosophy that complete disorder is impossible in sufficiently large structures. One manifestation of this philosophy is the following implication of a theorem of Ramsey \cite{ProblemFormalLogic} from 1930: For every graph $H$, there exists a graph $G$ such that every coloring of the edges of $G$ with red and blue contains a monochromatic copy of $H$. If $G$ satisfies this condition we say that $G$ \textit{arrows} $H$ and denote it by $G\rightarrow (H)_2$. We can then define for every graph $H$ the family $\mathcal{R}(H):=\{G \:\: | \:\: G\rightarrow (H)_2\}$ to be the set of all graphs that arrow $H$. Ramsey's theorem then asserts that $\mathcal{R}(H)\neq \varnothing$ for every graph $H$. Clearly, the arrow property $G \rightarrow (H)_2$ is  decreasing in $H$ i.e. $H_2 \subset H_1$ implies $\mathcal{R}(H_1) \subset \mathcal{R}(H_2)$. Aside from this assertion, it is not obvious how $\mathcal{R}(H_1)$ and $\mathcal{R}(H_2)$ relate for two general graphs $H_1$ and $H_2$. In fact, we do not know which graphs $H_1$ and $H_2$ satisfy $\mathcal{R}(H_1)=\mathcal{R}(H_2)$, which is the main theme on which we make some progress in this paper. Following Szabó, Zummstein, and Zürcher \cite{SzaZuZu},  let us call two graphs $H_1$ and $H_2$  \textit{Ramsey-equivalent} if $\mathcal{R}(H_1)=\mathcal{R}(H_2)$ and denote it by $H_1  \sim H_2$. \\

\begin{question}\label{qst: RamseyEquivalence}
    Characterize all pairs $H_1, H_2$ such that $H_1  \sim H_2$.
\end{question}

One approach towards Question \ref{qst: RamseyEquivalence} is through \textit{Ramsey distinguishing} graph parameters. A graph parameter $p$ is called Ramsey distinguishing over a graph family $\mathcal{F}$ if $p(H_1)\neq p(H_2)$ implies $H_1 \not \sim H_2$ for every pair of graphs $H_1,H_2 \in \mathcal{F}$, and a Ramsey distinguishing parameter over the family of all graphs is simply called \textit{Ramsey distinguishing}. Folkman \cite{Folkman} proved that the clique number of a graph, the maximum size of a complete subgraph, is Ramsey distinguishing. Nešet\v{r}il and Rödl \cite{NesetrilRodl} proved that the odd girth of a graph, the size of its smallest odd cycle, is Ramsey distinguishing. Recently, Reiher and Rödl \cite{reiher2023girth} proved that for every non-forest $H$, there exists a graph $G$ with the same girth as $H$ satisfying $G \rightarrow (H)_2$. Improving on a  result of Axenovich et al \cite{Axenovich}, Savery \cite{Savery} proved that the chromatic number of a graph is Ramsey distinguishing. In a line of work stretching through the papers \cite{FoxLin,Grinshpun,Simona}, it is shown that the minimum degree of a graph is Ramsey distinguishing over the family of all $3$\textit{-connected} bipartite graphs and all "typical" graphs of density significantly less than $n^{-2/3}$. \\

On the other hand, there are some results that establish the Ramsey equivalence of a pair of non-isomorphic graphs. For example, Liebenau and Bloom \cite{AnitaBloom} proved that for every $t \geq 4$, the graphs $K_t$ and $K_t+K_{t-1}$ are Ramsey equivalent. However, all instances of a pair of Ramsey equivalent graphs \cite{AnitaBloom,SzaZuZu,fox2014ramsey} contain at least one graph that is disconnected. This prompted Fox et al \cite{SzaZuZu}  to make the following more concrete question:
\begin{question}\label{qst: conneq}[\cite{fox2014ramsey} Question 4.3] Are there two non-isomorphic connected graphs $H_1$ and $H_2$ that are Ramsey equivalent?
\end{question}
Towards Question \ref{qst: conneq}, Clemens, Liebenau, and Reding \cite{clemens2020minimal} proved that there is no pair of non-isomorphic Ramsey equivalent $3$\textit{-connected} graphs. Their proof relies on the existence of certain signal sending gadgets, which are only known to exist for highly-connected graphs. It is only natural then to address the case of trees being the minimal connected graphs. Axenovich et al \cite{Axenovich} proved that every pair of trees of different order are not Ramsey equivalent conditioned on a weaker variant of the Erd\H{o}s-Sós conjecture. In 2026, OpenAI's GPT6 Astra produced a proof of the Erd\H{o}s-S\H{o}s conjecture implying the assertion above quite immediately. In this paper we make a progress towards Question \ref{qst: conneq} by resolving the case of trees.
\begin{theorem}\label{thm: main}
    For every tree $T$, there exists a graph $G_T$ such that $G_T \rightarrow (T)_2$ and $G_T \not \rightarrow (T')_2$ for any tree $T' \not \cong T$ with $v(T') \geq  v(T)$. 
\end{theorem}

The above theorem implies in a strong sense that no two trees are Ramsey equivalent and provides further evidence towards a negative answer to Question \ref{qst: conneq}. It must be noted that in \cite{Axenovich}, Axenovich et al prove that balanced trees are not Ramsey equivalent to any trees of higher order, independently from the correctness of the Erd\H{o}s-Sós conjecture. Their proof utilizes a construction resembling ours to the extent that given their priority, our construction must be treated as a variant of theirs. The argument towards the correctness of the construction is quite different. At the appropriate moment in the paper we shall relate the two constructions. In Section \ref{sec: prelimenaries} we gather a few lemmas needed for the proof and in Section \ref{sec: construction} we construct the graph $G_T$. Section \ref{sec: Remarks} is reserved for the concluding remarks.

\section{Preliminaries}\label{sec: prelimenaries}

The first element of this proof is the Erd\H{o}s-Sós Theorem as proved recently by OPENAI and explained in the expository paper of Wood \cite{wood2026erdossos}. It is worthwhile to note that an explanation of the same AI proof has been further elaborated and extended by two more papers \cite{riordan2026short,cummings2026erdossos}.
\begin{theorem}\label{thm: erdossos}[Erd\H{o}s-Sós Theorem \cite{wood2026erdossos}]
    For every integer $t \geq 2$, every graph with average degree greater than $t-2$ contains every tree on $t$ vertices.
\end{theorem}
We will additionally need a specific lemma from the proof of the Erd\H{o}s-Sós Theorem. Before we state the needed lemma, we must recall some definitions from \cite{wood2026erdossos}. Let $G$ be a graph on $n$ vertices, $T$ a tree on $t$ vertices, and $r \in V(T)$ a vertex of $T$ which we shall call a \textit{root}. Denote by $L(G)$ the set of all enumerations of the vertices of $G$ and by $M(G)$ we denote the set of all pairs $(\pi, i) \in L(G) \times [n]$ where $\pi=v_1,\dots ,v_n$ and $v_1v_i \in E(G)$. Finally, let us denote by $R(T,r)$ the set of all pairs $(\pi,i)\in M(G)$ such that there is a copy of $T$ contained in $G[\{v_1,\dots,v_i\}]$ with $r$ mapped to $v_1$. Draw a permutation $\pi \in L(G)$ uniformly at random and let $X^G_{T,r}$ be the random variable counting the number of indicies $i \in [n]$ such that $(\pi,i)\in R(T,r)$. The following lemma is the main lemma behind the proof of Theorem \ref{thm: erdossos}, rephrased in probabilistic terms for the sake of conciseness.
\begin{lemma}[\cite{wood2026erdossos}]\label{lem: erdossos}
    For every tree $T$ on $t \geq 3$ vertices and any $r \in V(T)$, we have 
    \begin{equation}\label{eq: discrepency}
    \mathbb{E}\bigl(X^G_{T,r}\bigr) \geq 
     \frac{1}{n} \sum_{v \in V(G)}\Bigl(d(v)-(t-2) \Bigr).
    \end{equation} 
\end{lemma}
Note that the summands in Equation (\ref{eq: discrepency}) above relate to the difference between the actual degrees in $G$ and the \textit{maximum} average degree in a graph that is $T$\textit{-free}. We will use Lemma \ref{lem: erdossos} to prove a max-degree stability version of Erd\H{o}s-Sós where we bound the number of vertices of high degree in a $T$\textit{-free} graph.
\begin{lemma}\label{lem: richvertices}
    Let $T$ be a tree on $t\geq 4$ vertices and $G$ be a $T$\textit{-free} graph on $n$ vertices. The number of vertices $v\in V(G)$ with degree at least $t-1$ is at most $n(t-2)-2e(G)$.
\end{lemma}
\begin{proof}
  Let $V^+$ be the vertices of $G$ of degree at least $t-1$. We want to prove that $|V^+|\leq n(t-2)-2e(G)$. Choose a leaf $u \in V(T)$ and let $r$ be its unique neighbour. We apply Lemma \ref{lem: erdossos} on the tree $T'=T-u$ rooted at $r$ to conclude that 
  \begin{equation}\label{eq: applieddisc}
      \mathbb{E}\bigl(X^G_{T',r} \bigr) \geq \frac{1}{n}\sum_{v \in V(G)}\bigl(d(v) - (t-3) \bigr).
  \end{equation}
  We first observe that for every permutation $\pi \in L(G)$ there exists at most one index $i \in [n]$ such that $(\pi,i)\in R(T',r)$: Indeed, suppose there is a permutation $\pi=v_1,\dots,v_n$ and $1<i<j \leq n$ such that $(\pi,i),(\pi,j)\in R(T',r)$. Since $(\pi,i)\in R(T',r)$, there is a copy $C$ of $T'$ in $G[\{v_1,\dots,v_i\}]$ with $v_1$ playing the role of $r$ and since $(\pi,j)\in R(T',r) \subset M(G)$ we have $v_1v_j \in E(G)$. This means that $G[\{v_1,\dots,v_i,v_j\}]$ contains a copy of $T$ with $r$ mapped to $v_1$ and $u$ mapped to $v_j$, contradicting the $T$\textit{-freeness} of $G$. Furthermore, for every permutation $\pi= v_1,\dots,v_n$ which maps an element of $V^+$ to $v_1$, we claim that $(\pi,i)\not\in R(T',r)$ for any $i \in [n]$. Suppose to the contrary that $(\pi,i)\in R(T',r)$  where $\pi$ is as above, then there exists a copy $C$ of $T'$ in $G[\{v_1,\dots,v_i\}]$ and $r$ mapped to $v_1$. $C$ uses at most $t-2$ vertices in $V(G)$ aside from $v_1$, and so there exists a vertex $w \in V(G)-V(C)$ such that $wv_1\in E(G)$. Appending $w$ to $C$ gives a copy of $T$, which is contradictory. Therefore we conclude that
  \begin{equation}\label{eq: othercount}
      \mathbb{E}(X^G_{T',r}) \leq 1- \frac{|V^+|}{n}.
  \end{equation}
  From Equations (\ref{eq: othercount}) and (\ref{eq: applieddisc}), we conclude that 
  \begin{equation}
      |V^+| \leq \sum_{v \in V(G)}\bigl(t-2-d(v)\bigr).
  \end{equation}
  The assertion then follows by the hand-shake lemma.
\end{proof}
The next ingredient in our proof is a family of special bipartite graphs, which we derive from a theorem of Sachs. 
\begin{theorem}[Sachs \cite{sachs1963regular}] \label{thm: sachs}
Given arbitrary fixed integers $d \geq 2$ and $g \geq 3$,  there exists a $d$\textit{-regular} graph $F$ with girth greater than $g$.
\end{theorem}
    We shall use the above theorem to prove the existence of slightly more special graphs.
    \begin{lemma}\label{lem: ExistenceSpecial}
        Given arbitrary integers $d \geq 2$ and $g \geq 3$, there exists a \textit{bipartite} graph $H=(A\cup D,E)$ satisfying the following: \begin{enumerate}
            \item \label{item: degrees} There exists two vertices $v^+,v^- \in A$ such that $d(v^+)=d+1$, $d(v^-)=d-1$ and $d(v)=d$ for all $v \in V(H)-\{v^+,v^-\}.$ 
            \item The girth of $H$ is greater than $g$.
            \item \label{item: distance}The distance between $v^+$ and $v^-$ in $H$ is greater than $g$.
        \end{enumerate}
      
    \end{lemma}
    \begin{proof}
        Let $F$ be a $d$\textit{-regular} graph with girth greater than $g$ as guaranteed by Theorem \ref{thm: sachs}. Let $F'=F \times K_2$ where $\times$ refers to the tensor product i.e. $F'$ is the graph with vertex set $V(F)\times [2]$ where $(v_1,u_1)\sim_{F'}(v_2,u_2)$ if an only if $v_1 \sim _F v_2$ and $u_1 \neq u_2$. $F'$ is sometimes called the canonical double cover of $F$. It is straight forward to see that $F'$ is bipartite: Indeed, one can take $V(F) \times \{1\}$ and $V(F) \times \{2\}$ as the two parts. Next, $F'$ is $d$\textit{-regular} since for any vertex $(v,u) \in V(F')$, we have $N_{F'}((v,u))=N_F(v)\times N_{K_2}(u)$ and therefore $|N_{F'}((v,u))|= d\times 1=d$. Lastly, we show that $gr(F')\geq gr(F)>g$. Suppose $F'$ contains a cycle $C$ of length  $\ell \leq g$ and enumerate the vertices of this cycle as $w_1,\dots,w_\ell,w_1$. Let $v_i$ be the projection of $w_i$ on $V(F)$, then by the definition of the tensor product $P:=v_1,\dots,v_\ell,v_1$ is a closed walk of length $\ell \leq g$ in $F$. Since $F$ has girth greater than $g$, we know that the closed walk $P$ spans a tree $S$ in $F$. Let $v$ be a leaf in that tree and $q$ be its unique neighbour. There must then be a section of $P$ of the sort $q,v,q$ which lifts in $C$ to a trail of the sort $(q, u_1), (v,u_2),(q,u_1)$ where $u_1,u_2 \in [2]$ are distinct. This immediately gives a contradiction since $C$ is a cycle and thus repeats no edge. \\
        To construct our graph $H$, we take two vertex disjoint copies of $F'$ say $F'_1$ and $F'_2$ and choose $v^+$ from  $V(F'_1)$ and $v^-$ from $V(F'_2)$ arbitrarily. Pick one neighbour $z$ of $v^-$ arbitrarily, delete the edge $zv^-$ and add the edge $zv^+$ instead and let $H$ be the resulting graph. Item \ref{item: degrees} follows immediately. The girth of $H$ is larger than the girth of $F'$ since $zv^+$ is a bridge and thus is not contained in any cycle. Next we prove Item \ref{item: distance}. Suppose for the sake of a contradiction that $\text{dist}_H(v^+,v^-) \leq g$ and let $P:=v^+,q_1,q_2\dots,v^-$ be a path of length $\ell \leq g$ connecting $v^+$ and $v^-$. We first note that $q_1$ must be $z$ as $zv^+$ is a bridge in $H$. Furthermore, the subpath $q_1,q_2,\dots,v^-$ live entirely inside $V(F'_2)$. This means that $v^-,z,q_2,\dots,v^-$ was a cycle of length $\ell \leq g$ inside $F'_2$ which is a copy of $F'$, a contradiction.  
    \end{proof}
    
We have now collected all the ingredients we need for our construction towards the proof of Theorem \ref{thm: main}.
\section{$G_T$ Construction and Proof}\label{sec: construction}
In this section we prove Theorem \ref{thm: main}. In that direction we shall construct for every tree $T$ on $t$ vertices a graph $G_T$ such that $G_T \rightarrow (T)_2$ while $G_T \not \rightarrow (T')_2$ for every tree $T'$ non-isomorphic to $T$ which satisfies $v(T') \geq t=v(T)$. For technical reasons we first deal with the corner case when $T$ is the star $K_{1,t-1}$ for some $t\geq 2$.

\begin{observation}
    For every $t \geq 2$, we have $K_{1,2t-3} \rightarrow K_{1,t-1}$. Furthermore, If $S$ is a tree and $K_{1,2t-3} \rightarrow S$, then $S$ is a subtree of $K_{1,t-1}$.
\end{observation}
\begin{proof}
    The first assertion follows by pigeon-hole and the second by considering an equitable coloring of the edges of $K_{1,2t-3}$
\end{proof}

We may now assume that the tree $T$ is not a star and thus $\Delta(T) \leq t-2$ and $t \geq 4$. Let $H=(A\cup D,E(H))$ be as in Lemma \ref{lem: ExistenceSpecial} with $d=t-1$ and $g = 10^6 t^{t^t}$ (here I simply need the girth to be sufficiently large in terms of $t$.) For every vertex $h \in V(H)$, let us denote by $E_h$ the set of edges incident to $h$ in $H$. We construct $G_T$ as follows: The vertices of $G_T$ are the edges of $H$. If $e_1, e_2 \in E_h$ for some $h \in V(H)-\{v^+\}$ then $e_1 e_2 \in E(G_T)$. Finally $G_T[E_{v^+}]$ is an arbitrary copy of $T$. Informally, $G_T$ is the line graph of $H$ with the clique corresponding to the vertex $v^+$ is replaced with a copy of $T$. Note that every edge of $G_T$ is called into existence by exactly one vertex of $H$: Indeed, if $f:=e_1e_2 \in E(G_T)$ then the vertex of intersection of $e_1$ and $e_2$, which we denote by $h_f$, is unique. The graph $G_T$ is then the edge-disjoint union of the cliques $G_T[E_h]$ and a copy of $T$ induced on $G_T[E_{v^+}]$. Every non-singleton clique lives entirely inside $G_T[E_h]$ for one unique $h \in V(H)$. Furthermore, the graphs $(G_T[E_h])_{h\in A}$ are vertex disjoint and similarly for $h$ ranging over $D$. We prove that the average degree of $G_T$ is slightly less than $2(t-2)$ with an error term approaching zero as the number of vertices of $G_T$ (or $H$) grow arbitrarily.

\begin{remark}
    Axenovich et al \cite{Axenovich} take the line graph of a high girth regular bipartite graph. The only difference in our construction is the $T$ gadget we create at the vertex $v^+$ (and the consequence for $v^-$.) Our argument for the correctness of the construction however differ from Axenovich's approach and utilize the new proof of the Erd\H{o}s-Sós conjecture as illustrated by Wood.
\end{remark}

\begin{proposition}\label{prop: e(G_T)}
The number of edges in the graph $G_T$ is exactly $e(G_T)= v(G_T)(t-2) - \frac{1}{2}(t-2)(t-1)+1.$
    
\end{proposition}
\begin{proof}
First let us count the number of vertices of $G_T$ 
\begin{equation}\label{eq: v(G_T)}
    v(G_T)= e(H)= \frac{1}{2} \sum_{v \in V(H)}d(v)= (v(h)-2)(t-1)+(t-2)+t=\frac{1}{2}v(H)(t-1).
\end{equation}
     Indeed, $H$ is obtained from a $(t-1)$\textit{-regular} graph by deleting an edge and adding another. The edge set of $G_T$ is the disjoint union of edges from $\{G_T[E_h]\}_{h \in H}$. Therefore, we have  
     \begin{align}
         e(G_T)&= (v_H-2) \binom{t-1}{2}+ \binom{t-2}{2}+ t-1 \\
         &= \frac{1}{2}v(H)(t-1)(t-2)-(t-2)(t-1)+\frac{1}{2}(t-2)(t-3)+t-1.
     \end{align}
         Substituting in Equation \ref{eq: v(G_T)}, we get 
         \begin{equation}
             e(G_T)= v(G_T)(t-2) - \frac{1}{2}(t-2)(t-1)+1.
         \end{equation}
     
\end{proof}

The above computation asserts that our construction is arbitrarily close to an extremal one. In the next proposition, we show that even though $G_T$ has many edges, $G_T \not \rightarrow (T')_2$ if $T'$ is not our intended tree.
\begin{proposition}
     If $T' \not \cong T$ is a tree on at least $t$ vertices, then $G_T \not \rightarrow (T')_2$. 
\end{proposition}
\begin{proof}
    Consider the following coloring scheme of the edges of $G_T$: For every $f \in E(G_T)$, if $h_f \in A$ then $f$ is colored red and if $h_f \in D$ then $f$ is colored blue. The blue graph under this scheme is the vertex disjoint union of $|D|$ cliques of size $t-1$. Since $T'$ is a connected graph on at least $t$ vertices, we conclude that the blue color class is $T'$\textit{-free}. Similarly, the red graph under this scheme is the vertex disjoint union of one clique of size $t-2$, $|A|-2$ cliques of size $t-1$, and one copy of $T$ and the red color class is also $T'$\textit{-free}.
\end{proof}

We now turn to the more involved assertion in our proof: $G_T \rightarrow (T)_2$. To that end, assume for the sake of a contradiction that there exists a coloring scheme $\chi$ of the edges of $G_T$ with red and blue which does not contain a monochromatic copy of $T$. Let us call a vertex $v$ of $H$ \textit{pure} (red/blue) if $G_T[E_h]$ is a monochromatic (red/blue) clique of size $t-1$ and impure otherwise and denote by $I$ the set of impure vertices. Note that $v^+$ and $v^-$ are both impure. Impure vertices other than $v^+$ and $v^-$ are called ordinary. Furthermore, let us call a vertex of $G_T$ (an edge of $H$) muggle if at least one of its endpoints is impure and denote by $M$ the set of muggle edges of $H$. It follows immediately that \\
 
\begin{equation}\label{eq: muggleimpure}
    |I| \leq 2 |M|.
\end{equation}  
\begin{proposition}\label{prop: 3path}
    Suppose $u,w,v$ are three vertices of $H$ such that $u$ is pure red (blue), $\{wu,wv\} \in E(G_T)$, and $uwv$ is a $P_3$, then $\{wu,wv\}$ is colored blue (red) according to $\chi$. 
\end{proposition}
\begin{proof}
   We assume that $u$ is pure red as the other case is symmetric. If $\{wu,wv\}$ is colored red according to $\chi$, then $G_T[E_u \cup \{wv\}]$ is a red $K_{t-1}$ with a pendant edge. One can embed a red $T$ in $G_T$ by first mapping an arbitrary leaf $\ell$ of $T$ to $wv$, mapping the unique neighbour of $\ell$ in $T$ to $wu$, and embedding the remaining vertices of $T$ arbitrarily into $E_u-\{wu\}$. Since $\chi$ was assumed to contain no monochromatic copy of $T$, we have arrived at a contradiction.
\end{proof}

 \begin{corollary}\label{cor: sametype}
        Fix a vertex $w \in V(H)$ and suppose that $u$ and $v$ are two pure vertices in the neighborhood of $w$ such that $\{wu,wv\} \in E(G_T)$, then either both $u$ and $v$  are pure red or both of them are pure blue. 
    \end{corollary}
    \begin{proof}
        Suppose that there are vertices $u$ and $v$ that are pure red and blue respectively such that $uwv$ is a path of length three. By applying proposition \ref{prop: 3path} twice we conclude that the edge $wu,wv$ must be colored both blue and red, a contradiction.
    \end{proof}
 The following lemma will be instrumental to our proof.
 \begin{lemma}\label{lem: degree2}
     Every ordinary impure vertex in $H$ is adjacent to at least two impure vertices. 
 \end{lemma}
\begin{proof}
    For the sake of contradiction suppose there exists an ordinary impure vertex $w$ which has at most one neighbour that is impure. By Corollary \ref{cor: sametype}, we may assume without a loss of generality that all its pure neighbours are pure red (here we have used that since $w$ is ordinary, for any $u,v \in N_{H}(w)$, we have $\{wu,wv\} \in E(G_T)$.) To establish our contradiction, we show that $w$ is in fact pure blue. Suppose $u,v$ are two neighbours of $w$, then at least one of them, say $u$, is pure red. By Proposition \ref{prop: 3path}, the edge $\{wu,wv\}$ is colored blue. This implies that $G_T[E_w]$ is a blue clique of size $t-1$, and thus $w$ is a pure vertex.    
\end{proof}
Next, we upper bound the number of muggle edges in $H$. Notice that by \ref{eq: muggleimpure}, this implies an upper bound on the number of impure vertices of $H$. Let us denote by $R$ the spanning subgraph of $G_T$ containing all edges colored red according to $\chi$. We similarly define the graph $B$ and recall that both $B$ and $R$ are $T$\textit{-free} by definition of the coloring scheme $\chi$. For a graph $G$, let us set $\gamma(G):= \sum_{v \in V(G)}t-2-d(v)$.  

\begin{proposition}\label{prop: baddegree}
    Let $V^+_R$ be the vertices of degree greater than $t-2$ in $R$ and $V_R^-$ denote the vertices of $R$ of degree less than $t-2$ and define $V^+_B$ and $V^-_B$ similarly. We have $|V_R^+|+|V_R^-|+|V_B^+|+|V_B^-|\leq (t+4)^3.$ 
\end{proposition}
    
\begin{proof}
    By a direct application of Lemma \ref{lem: richvertices}, we get $V^+_R \leq \sum_{v \in V(R)}t-2-d_R(v)=\gamma(R).$ We also note that
    \[|V^-_R|\leq \gamma(R) + |V^+_R| (\Delta(R)-t+2),\]
    since each vertex $v \in V^-_R$ increases the sum in $\gamma(R)$ by at least one and and each vertex in $V^+_R$ decreases the sum in $\gamma(R)$ by at most $\Delta(R)-t+2$. In our case $\Delta(R)\leq \Delta(G_T)\leq 2t.$ and thus 
\[|V^-_R| + |V^+_R| \leq \gamma(R)(t+4).\]
Here we need to note that $\gamma(R)$ is non-negative since $R$ is a $T$\textit{-free} graph and the Erd\H{o}s-Sos theorem states that $\sum_{v\in V(R)}(t-2)-d_R(v)\geq0$. The case for the blue graph is analogous. We can then conclude that
\begin{align}
    |V^+_R|+|V^+_B|+|V^-_R|+|V^-_B| &\leq (t+4)\Bigl(\sum_{v \in V(G_T)}(t+2)-d_R(v)+(t-2)-d_B(v)\Bigr) \\
    &=(t+4)\Bigl(\sum_{v \in V(G_T)}2(t-2)-d_{G(T)}(v)\Bigr)\leq (t+4)^3.
\end{align}
Where we have used Proposition \ref{prop: e(G_T)} for the last inequality.
\end{proof}

Eventually, we want to reach the conclusion that since $\chi$ contains no monochromatic copy of $T$ and $e(G_T)$ is almost twice the number of edges in an extremal graph for $T$, most vertices in $G_T$ will behave under $\chi$ as we would typically expect them to in an extremal graph for $T$. The extremal graph for $T$ is a disjoint union of cliques of size $t-1$, which leads us to our next lemma. Note that if a vertex of $G_T$ has a $K_{t-1}$ red component and a $K_{t-1}$ blue component then it is not a muggle vertex. 
\begin{lemma}
    There are at most $2(t+4)^3 t^{t+1}$ impure vertices of $H$ under the coloring scheme $\chi$.
\end{lemma}
\begin{proof} Fix a vertex $v \in V(G_T)$ and suppose its connected component in $R$ is not a $K_{t-1}$. We first make the following claim 
\begin{claim}
    $\text{dist}:=\text{dist}_R(v, V_R^+\cup V_R^-) \leq t.$
    
\end{claim}
\begin{proof}
    Suppose for the sake of a contradiction that $\text{dist}>t$, then both $v$ and its neighbours in $R$ have red degree exactly $t-2$. If the closed red neighbourhood of $v$ is a red clique then it must also be a component since the red degree of $v$ and its red neighbours is exactly $t-2$. However, this means that $v$ is in a red component that is a $K_{t-1}$, a contradiction. We may therefore assume the existence of $u,w \in N_R(v)$ such that $u,w \notin E(R)$. Since $T$ is not a star, every vertex of $T$ has degree at most $t-2$ and there exists a path of length three, say $xyzr$ in $T$ where $x$ is a leaf. One can embed the tree $T-x$ in $R$ by first embedding $y$ to $w$, $z$ to $v$ and $r$ to $u$, then the remaining vertices of $T-x$ may be embedded in the usual manner (leaf by leaf). 
     This procedure work as long as we keep using vertices of $R$ of red degree $t-2$ (or higher), but this is guaranteed by the distance assumption. Finally one can embed the leaf $x$ in an unused neighbour of $w$ giving us a red $T$, a contradiction.  
\end{proof}
From here we can conclude that every vertex $v$ in $R$ whose connected component is not a $K_{t-1}$ must be of distance at most $t$ to $V^+_R \cup V^-_R$, and thus there exist at most 
\[\Bigl(|V_R^{+}|+|V^{-}_R|\Bigr)(1+2t+2t^2+\dots+2t^{t} ) \]
vertices of $R$ not in a connected component that is a $K_{t-1}$. Indeed, one can reach every vertex that is not in a $K_{t-1}$ red component by starting from the nearest vertex in $V^+_R \cup V^-_R$ and branching at most $t$ steps. While the first step might branch $\Delta(R) \leq \Delta(G_T)\leq 2t$ times, all the remaining steps branch at most $t-2$ times.  The same bound applies in the blue graph. This gives us that there are most 
\[2\Bigl( |V_R^{+}|+|V^{-}_R|+|V_B^{+}|+|V^{-}_B|\Bigr) t^{t+1} \] vertices of $G_T$ that are muggles. Hence, using Equation \ref{eq: muggleimpure} and Proposition \ref{prop: baddegree}, we conclude that there are at most 
\[4(t+4)^3 t^{t+1}\] vertices of $H$ that are impure or in other words $|I|\leq 2(t+4)t^{t+1}$.
\end{proof}

Now we can finally prove that $\chi$ actually contains a monochromatic copy of $T$ and conclude the proof of our main theorem. If we take the restriction of the graph $H$ to the impure vertices $H[I]$, we notice that every ordinary impure vertex has degree at least $2$ in $H[I]$ (Lemma \ref{lem: degree2}). On the other hand, $H[I]$ cannot contain a cycle since $|I|\leq 4(t+4)^3t^{t+1}< 10^6 t^{t^t}=g$ and $H$ does not contain a cycle of length at most $g$. Since $H[I]$ does not contain a path of length at most $g$ between $v^+$ and $v^-$ we conclude that $I=\{v^+,v^-\}$ and every neighbour of $v^+$ is in fact pure. By Corollary \ref{cor: sametype}, we may assume that all neighbours of $v^+$ are pure of the same type, say all pure red (here we have used that the graph $G_T[E_{v^+}]$ is a copy of $T$ and so in particular is connected.) By Proposition \ref{prop: 3path}, we conclude that all edges in $G_T[E_{v^+}]$ are colored blue and therefore we have a monochromatic, in this case blue, copy of $T$ in $G_T$ under the coloring scheme $\chi$, a contradiction.

\section{Concluding Remarks}\label{sec: Remarks}

In this work we proved that no two trees are Ramsey equivalent. This is a step towards resolving a question of Fox et al \cite{fox2014ramsey} about the existence of two connected non-isomorphic graphs that are Ramsey equivalent. While earlier work on the subject has made some progress on the question, as Clemens et al \cite{clemens2020minimal} determined that no two $3$\textit{-connected} graphs are Ramsey equivalent, this proof attacks an inherently different subclass of connected graphs, namely trees, where the signal senders at our disposal are of no use. The argument as presented is limited to the case of trees, since we utilized the recent proof of the Erd\H{o}s-Sós Theorem. We reiterate the aforementioned question of Fox  et al :
\begin{question}(Inspired from \cite{fox2014ramsey})
    Are there two non-isomorphic connected graphs that are Ramsey equivalent?
\end{question}
   The first blue-print of the construction $G_T$ was simply $\tilde{G}_T:=T\: \square \: K_{t-1}$. This graph has a smaller average degree than $G_T$ and thus it is harder to prove it arrows $T$. The natural coloring of the edges with red and blue depending on the coordinate the edge utilizes immediately gives away that $\tilde{G}_T \not \rightarrow(T')_2$ for any $T'$ non-isomorphic to $T$ and has at least the same order. I could not find an example of a tree $T$ where $\tilde{G}_T \not\rightarrow (T)_2$ and I find the following question interesting:
   \begin{question}
       Is it true that for every tree $T$ on $t \geq 4$ vertices, we have $T \: \square \:K_{t-1} \rightarrow (T)_2$?
   \end{question}
\textbf{AI Declaration.} No generative AI was used towards the making of this note. \\
\textbf{Acknowledgment} The author would like to thank Anita Liebenau for communicating the problem, Recep Altar Ciceksiz for a fruitful discussion, and Jack Allsop and Peter Martin for going through the proof and pointing out some small errors.

\pagebreak
\bibliographystyle{plain}
\bibliography{bibliography}
\end{document}